\documentclass[11pt]{amsart}
\usepackage[T1]{fontenc}
\usepackage[utf8]{inputenc}
\usepackage{lmodern}
\usepackage{amsmath,amssymb,amsthm,mathtools}
\usepackage{microtype}
\usepackage{needspace}
\usepackage[margin=1.1in]{geometry}
\usepackage[hidelinks]{hyperref}
\usepackage{xcolor}
\usepackage[shortlabels]{enumitem}

\newtheorem{theorem}{Theorem}
\newtheorem{lemma}[theorem]{Lemma}
\newtheorem{auxlemma}{Lemma}[theorem]
\newtheorem{proposition}[auxlemma]{Proposition}
\newtheorem{corollary}[auxlemma]{Corollary}
\theoremstyle{definition}
\newtheorem{definition}[auxlemma]{Definition}
\newtheorem{example}[auxlemma]{Example}
\theoremstyle{remark}
\newtheorem{remark}[auxlemma]{Remark}
\newtheorem{question}{Question}

\newcommand{\N}{\mathbb N}
\newcommand{\Z}{\mathbb Z}
\newcommand{\Q}{\mathbb Q}
\newcommand{\F}{\mathbb F}
\newcommand{\Zp}{\mathbb Z_p}
\newcommand{\Qp}{\mathbb Q_p}
\newcommand{\m}{\mathfrak m}
\newcommand{\Oh}{\mathcal O}
\newcommand{\Ore}{D\langle z;\sigma,\delta\rangle}
\DeclareMathOperator{\Aut}{Aut}
\DeclareMathOperator{\diag}{diag}
\DeclareMathOperator{\id}{id}
\newcommand{\End}{\operatorname{End}}
\newcommand{\rk}{\operatorname{rk}}

\newcommand{\Qr}{Q_{\mathrm r}}
\newcommand{\Gauss}[1]{\left\lVert #1\right\rVert_{\mathrm G}}

\title{Noncommutative Skolem--Mahler--Lech Theorem}
\author{Andr\'e Duarte}
\date{}

\begin{document}
\begin{abstract}
The Skolem--Mahler--Lech theorem describes the zero set of a linear
recurrence sequence over a field of characteristic zero as a finite union
of arithmetic progressions and a finite set. We study skew linear
recurrence sequences associated with automorphisms of noncommutative
rings. We prove the same conclusion for finite-dimensional algebras in
characteristic zero and for right discrete valuation rings of
characteristic zero with finite residue field, provided that the
recurrence coefficients have finite orbits under the automorphism.
For a Wedderburn characteristic polynomial, we also obtain a skew generalized power-sum representation. Finally, we
prove a Strassmann theorem for restricted Ore series over complete valued
division rings.
\end{abstract}
\maketitle

\section{Introduction}

Throughout, $\N=\{0,1,2,\ldots\}$, and rings are associative with identity. A subset of $\N$ has the \emph{SML property}
if it is a union of a finite set and finitely many sets $b+d\N$, where $b\geq 0$, $d\geq 1$.
Equivalently, its membership function is eventually periodic. In
particular, sets with the SML property are closed under finite unions,
finite intersections, and finite modifications.

For a field $F$ of characteristic zero, the classical
Skolem--Mahler--Lech theorem has the following familiar formulations
\cite{Lech, Mahler, Skolem33,Skolem34}.

\begin{theorem}[Skolem--Mahler--Lech]\label{thm:classical}
In each of the following situations, the indicated zero set has the SML
property.
\begin{enumerate}[(A)]
\item If a sequence in $F$ satisfies
	\[
	s_n=a_1s_{n-1}+\cdots+a_ks_{n-k}\qquad(n\geq k),
	\quad a_1,\ldots,a_k\in F,
	\]
	then $\{n:s_n=0\}$ has the SML property.
\item If $T(x)\in F(x)$ is regular at $0$ and
      $T(x)=\sum_{n\geq0}s_nx^n$, then $\{n:s_n=0\}$ has the SML property.

\item If $V$ is a finite-dimensional $F$-vector space, $\Phi\in\End_F(V)$,
      $v\in V$, and $W\subseteq V$ is a linear subspace, then
      $\{n:\Phi^nv\in W\}$ has the SML property.
\end{enumerate}
\end{theorem}

Statement~(A) is the standard recurrence formulation of the
Skolem--Mahler--Lech theorem. The generating series in~(B) is
rational if and only if its coefficients satisfy a linear recurrence
for all sufficiently large indices. Such an eventual recurrence
can be written in the form of~(A) by increasing its length and
appending zero coefficients. To deduce~(C) from~(A), apply the
Cayley--Hamilton theorem to $\Phi$ and then project the resulting
identities to $V/W$. Relative to a fixed $F$-basis of $V/W$, each
coordinate of $\Phi^n v+W$ is a scalar linear recurrence sequence.
Consequently, the set
$\{n\in\mathbb{N}:\Phi^n v\in W\}$ is the intersection of finitely
many zero sets having the SML property, and hence has the SML
property itself. This orbit formulation places the theorem within
the dynamical Mordell--Lang framework; see~\cite{BellLagarias,Bell,BGT}
for related results.

Let $R$ be a ring and $\sigma\in\Aut(R)$. We call $(s_n)_{n\geq0}$ a
\emph{skew linear recurrence sequence} if there are $k\geq1$ and
$a_1,\ldots,a_k\in R$ such that
\begin{equation}\label{eq:skewrec}
  s_n=\sum_{j=1}^k a_j\sigma^j(s_{n-j})\qquad(n\geq k).
\end{equation}
The automorphism $\sigma$ has \emph{locally finite order} if,
for every $a\in R$, there exists an integer $m=m(a)\geq1$
such that $\sigma^m(a)=a$. Equivalently, every $\sigma$-orbit
$\{\sigma^n(a):n\in\mathbb{Z}\}$ is finite.

We refer the reader to Sections~\ref{sec:prelim} and \ref{sec:recurrences}
for the relevant definitions and conventions. The principal results are
as follows.

\begin{theorem}\label{thm:dvr}
Let $R$ be a right discrete valuation ring of characteristic zero with
finite residue field, and let $\sigma\in\Aut(R)$ have locally finite
order. The zero set of every skew linear recurrence sequence in $R$ has
the SML property. More generally, it suffices that the coefficients in
\eqref{eq:skewrec} have finite $\sigma$-orbits.
\end{theorem}

\begin{theorem}\label{thm:finitealg}
Let $F$ be a field of characteristic zero, let $A$ be a finite-dimensional
$F$-algebra, and let $\sigma\in\Aut(A)$ have locally finite order. The
zero set of every skew linear recurrence sequence in $A$ has the SML
property. More generally, it suffices that the recurrence coefficients have finite
$\sigma$-orbits.
\end{theorem}

The key observation, made precise in Lemma~\ref{lem:periodic},
is that $u_n=\sigma^{-n}(s_n)$ satisfies a recurrence with periodic
coefficients. Passing to residue classes of the period gives ordinary
linear dynamics on a finite-dimensional vector space. In the valuation
ring case, the required finite-dimensional ambient algebra is obtained
from the completion of $R$.

The paper is organized as follows. Section~2 recalls the necessary
preliminaries. Section~3 develops a matrix description of skew linear
recurrences and establishes a generalized power-sum representation
for recurrences whose associated polynomial is a Wedderburn polynomial.
Section~4 proves a Strassmann theorem for restricted Ore series and
presents the corresponding result for scalar zeros in finite-dimensional
$\mathbb{Q}_p$-algebras. Theorems~2 and~3 are proved in Sections~5 and~6,
respectively. Section~7 presents some open questions.

\section{Preliminaries}\label{sec:prelim}

We use $D$ for a division ring, $R$ for a general ring or valuation ring,
and $F$ for a commutative field of scalars. An $F$-algebra is understood
to have $F$ in its center. Background on skew fields and Ore polynomials
can be found in \cite{Cohn,Jacobson,LLO}.

\subsection{Evaluation of Ore polynomials}
Let $\sigma$ be an endomorphism of $R$ and let $\delta$ be a left
$\sigma$-derivation, so that $\delta(ab)=\sigma(a)\delta(b)+\delta(a)b$. The Ore extension $R[t;\sigma,\delta]$ consists of polynomials with
coefficients on the left, with multiplication determined by
\[
  ta=\sigma(a)t+\delta(a)\qquad(a\in R).
\]
When $\delta=0$ we write $R[t;\sigma]$.

For $a\in R$, division on the right by the monic polynomial $t-a$
gives a unique expression
\[
  f(t)=q(t)(t-a)+f(a),\qquad f(a)\in R.
\]
This defines the \emph{right evaluation} of $f$ at $a$. Put
\begin{equation}\label{eq:generalnorm}
  N_0^{\sigma,\delta}(a)=1,\qquad
  N_{n+1}^{\sigma,\delta}(a)
   =\sigma\bigl(N_n^{\sigma,\delta}(a)\bigr)a
     +\delta\bigl(N_n^{\sigma,\delta}(a)\bigr).
\end{equation}
Then $f(a)=\sum_i f_iN_i^{\sigma,\delta}(a)$ for
$f(t)=\sum_i f_it^i$.

For $u\in R^\times$ define
\[
  a^u=\sigma(u)au^{-1}+\delta(u)u^{-1}.
\]
These transformations define an equivalence relation, called
\emph{$(\sigma,\delta)$-conjugacy}; write
$\Delta_{\sigma,\delta}(a)=\{a^u:u\in R^\times\}$.
Over a division ring, the right-evaluation product formula is
\begin{equation}\label{eq:producteval}
 (fg)(a)=
 \begin{cases}
  0,&g(a)=0,\\
  f\bigl(a^{g(a)}\bigr)g(a),&g(a)\ne0.
 \end{cases}
\end{equation}

\subsection{Algebraic sets and Wedderburn polynomials}
Let $S=D[t;\sigma,\delta]$. For $\mathcal T\subseteq S$ and $Y\subseteq D$
set
\[
  Z(\mathcal T)=\{a\in D:f(a)=0\text{ for all }f\in\mathcal T\},
  \qquad
  I(Y)=\{f\in S:f(a)=0\text{ for all }a\in Y\}.
\]
The set $I(Y)$ is a left ideal. The \emph{$P$-closure} of $Y$ is
$\overline Y=Z(I(Y))$, and $Y$ is \emph{$P$-closed} if
$Y=\overline Y$. An element $a$ is $P$-independent of $Y$ if
$a\notin\overline Y$. A set $B$ is $P$-independent if every $b\in B$
is $P$-independent of $B\setminus\{b\}$. A $P$-independent set $B\subset Y$ together with
$\overline B=\overline Y$ is a \emph{$P$-basis} of $Y$.

The set $Y$ is \emph{algebraic} if $I(Y)\ne0$. Its minimal polynomial
$f_Y$ is the monic generator of $I(Y)$, and its rank is
$\rk(Y)=\deg f_Y$. A monic polynomial $f\in S$ is a
\emph{Wedderburn polynomial}, or $W$-polynomial, if $f=f_{Z(f)}$.
For such a polynomial of degree $k$, its zero set has a $P$-basis of
size $k$; the associated skew Vandermonde matrix is invertible
\cite[Theorem~5.8]{LLO}.

\subsection{Right quotient division rings}
A domain $R$ satisfies the \emph{right Ore condition} if
\[
  aR\cap bR\ne0\qquad(a,b\in R\setminus\{0\}).
\]
In this case its right quotient division ring $\Qr(R)$ exists, and
every element has the form $ab^{-1}$ with $a,b\in R$ and $b\ne0$.
An automorphism of $R$ extends uniquely to $\Qr(R)$ by
$\sigma(ab^{-1})=\sigma(a)\sigma(b)^{-1}$. These sided conventions will
be used throughout.

\section{Skew linear recurrence sequences}\label{sec:recurrences}

Let $D$ be a division ring and $\sigma\in\Aut(D)$. The skew Laurent
series division ring $D((t;\sigma))$ consists of series
$\sum_{i\geq-r}c_it^i$ with multiplication given by
$t^ia=\sigma^i(a)t^i$. Its division subring generated by $D[t;\sigma]$
is denoted $D(t;\sigma)$.

Fix a recurrence \eqref{eq:skewrec} of length $k$, and associate with it
the monic \emph{characteristic polynomial}
\begin{equation}\label{eq:recpoly}
  f(t)=t^k-\sum_{j=1}^ka_jt^{k-j}\in D[t;\sigma^{-1}].
\end{equation}
The corresponding reciprocal polynomial is
\[
  f^*(t)=f(t^{-1})t^k=1-\sum_{j=1}^ka_jt^j\in D[t;\sigma],
\]
where substitution is made in $D((t;\sigma))$. For
$S(t)=\sum_{n\geq0}s_nt^n$, equation~\eqref{eq:skewrec} says exactly that
$f^*(t)S(t)$ is a polynomial of degree less than $k$.
Conversely, rational skew power series satisfy an eventual recurrence
of this form; see \cite[Proposition~2.3.3]{Cohn}. Increasing $k$ if
necessary gives a recurrence starting at $n=k$.

In this section abbreviate
$N_n(a)=N_n^{\sigma^{-1},0}(a)$. Thus
\[
  N_0(a)=1,\qquad N_{n+1}(a)=\sigma^{-1}(N_n(a))a.
\]
For matrices, $\sigma$ always acts entrywise, but the following iterated
products use \emph{matrix multiplication}:
\begin{align*}
  N_0(B)&=I,& N_{n+1}(B)&=\sigma^{-1}(N_n(B))B,\\
  \widetilde N_0(B)&=I,&
  \widetilde N_{n+1}(B)&=B\sigma(\widetilde N_n(B)).
\end{align*}

\begin{auxlemma}\label{lem:matrixiterates}
For a square matrix $B$ over $D$ and $m,n\geq0$,
\[
  \widetilde N_n(B)=B\sigma(B)\cdots\sigma^{n-1}(B),\qquad
  \widetilde N_{n+m}(B)
       =\widetilde N_n(B)\sigma^n(\widetilde N_m(B)).
\]
If column vectors satisfy $y_{n+1}=B\sigma(y_n)$, then
$y_n=\widetilde N_n(B)\sigma^n(y_0)$.
\end{auxlemma}
\begin{proof}
The conclusion is clear if $n=0$, and follows by induction on $n$.
\end{proof}

Let $C_f\in \mathrm{M}_{k}(D)$ be the \emph{companion matrix} of $f$ defined by
\begin{equation*}
	C_f=
	\begin{pmatrix}
		0 & 1 & 0 & \dots & 0 \\	
		0 & 0 & 1 & \dots & 0 \\	
		\vdots & \vdots & \vdots &\dots & \vdots \\
		0 & 0 & 0 & \dots & 1 \\
		a_k & a_{k-1} &a_{k-2}& \dots & a_1
	\end{pmatrix}.
\end{equation*}		

The \emph{Vandermonde matrix} on the elements $\alpha_1,\ldots, \alpha_k \in D$, denoted by $V_k(\alpha_1,\ldots, \alpha_k)$, is the $k\times k$ matrix defined by
\begin{equation*}
	V_k(\alpha_1,\ldots, \alpha_k)=
	\begin{pmatrix}
		1 & 1 & \cdots & 1 \\
		N_1(\alpha_1) & N_1(\alpha_2) & \cdots & N_1(\alpha_k) \\
		\vdots & \vdots & & \vdots \\
		N_{k-1}(\alpha_1) & N_{k-1}(\alpha_2) & \cdots & N_{k-1}(\alpha_k)
	\end{pmatrix}.
\end{equation*}		
If $f$ is a $W$-polynomial and the $\alpha_j$ form a $P$-basis of
$Z(f)$, the matrix $V=V_k(\alpha_1,\ldots,\alpha_k)$ is invertible and
\begin{equation}\label{eq:diagonalization}
  C_fV=\sigma^{-1}(V)\diag(\alpha_1,\ldots,\alpha_k).
\end{equation}
Indeed, the first $k-1$ rows express the recursion defining $N_i$,
and the last row expresses $f(\alpha_j)=0$.

For a sequence satisfying \eqref{eq:skewrec}, define
\[
  v_n=
  \bigl(\sigma^k(s_n),\sigma^{k-1}(s_{n+1}),\ldots,
             \sigma(s_{n+k-1})\bigr)^{\mathsf T}.
\]
Directly from the recurrence,
\begin{equation}\label{eq:vrec}
  v_{n+1}=\sigma(C_f)\sigma(v_n),\qquad
  v_n=\sigma(\widetilde N_n(C_f))\sigma^n(v_0).
\end{equation}
For the last coordinate, this is the identity
$\sigma(s_{n+k})=\sum_j\sigma(a_j)\sigma^{j+1}(s_{n+k-j})$;
the other coordinates are shifts. The second equality follows from
Lemma~\ref{lem:matrixiterates}.

\begin{lemma}\label{lem:diagonalrec}
Suppose that $f$ in \eqref{eq:recpoly} is a $W$-polynomial, and let
$\{\alpha_1,\ldots,\alpha_k\}$ be a $P$-basis of $Z(f)$. Put
$\beta=(\beta_1,\ldots,\beta_k)^{\mathsf T}=V^{-1}v_0$. Then
\[
  v_n=V\bigl(N_n(\sigma^n(\alpha_j))\sigma^n(\beta_j)\bigr)_{j=1}^k
  \qquad(n\geq0).
\]
\end{lemma}
\begin{proof}
Applying $\sigma$ to \eqref{eq:diagonalization} gives
$\sigma(C_f)\sigma(V)=V\diag(\sigma(\alpha_j))$.
Consequently $w_n=V^{-1}v_n$ satisfies
\[
  w_{n+1}=\diag(\sigma(\alpha_j))\sigma(w_n),\qquad w_0=\beta.
\]
Its $j$th coordinate is
\[
  \sigma(\alpha_j)\sigma^2(\alpha_j)\cdots
    \sigma^n(\alpha_j)\sigma^n(\beta_j)
  =N_n(\sigma^n(\alpha_j))\sigma^n(\beta_j),
\]
as required.
\end{proof}

\begin{theorem}[Skew generalized power sum]\label{thm:powersum}
Under the hypotheses of Lemma~\ref{lem:diagonalrec},
\begin{equation}\label{eq:powersumall}
  s_n=\sum_{j=1}^k
       N_n\bigl(\sigma^{n-k}(\alpha_j)\bigr)
       \sigma^{n-k}(\beta_j)\qquad(n\geq0).
\end{equation}
In particular,
\[
  s_{n+k}=\sum_{j=1}^k
       N_{n+k}\bigl(\sigma^n(\alpha_j)\bigr)\sigma^n(\beta_j)
       \qquad(n\geq0).
\]
The coefficients $\beta_j$ belong to the division subring generated by
the entries of $V$ and $v_0$.
\end{theorem}
\begin{proof}
The first row of $V$ consists of ones. Taking the first coordinate in
Lemma~\ref{lem:diagonalrec} and applying $\sigma^{-k}$ gives
\eqref{eq:powersumall}. Replacing $n$ by $n+k$ gives the second formula.
The assertion about $\beta$ follows by Gaussian elimination over the
division subring generated by the entries of $V$ and $v_0$.
\end{proof}

\section{Noncommutative Strassmann's theorem}\label{sec:strassmann}

Let $D$ be a division ring complete with respect to a multiplicative
non-Archimedean absolute value $|\cdot|$, and set
$\Oh=\{a\in D:|a|\leq1\}$. Let $\sigma\in\Aut(D)$ and let $\delta$ be a
left $\sigma$-derivation. Throughout this section we assume that
\begin{equation}\label{eq:bounds}
	|\sigma(a)|=|a|,\qquad |\delta(a)|\leq |a|\qquad(a\in D).
\end{equation}
We first construct a ring of restricted Ore series in which right evaluation
is defined on $\Oh$. 

For $p(z)=\sum_{n=0}^m p_nz^n\in D[z;\sigma,\delta]$, we define
\[
\Gauss{p}=\max_{0\leq n\leq m}|p_n|,\qquad \Gauss{0}=0,
\]
the \emph{Gauss norm} on $D[z;\sigma,\delta]$.

Consider the space
\[
D\langle z;\sigma,\delta\rangle
=
\left\{
\sum_{n\geq0} f_nz^n :
f_n\in D,\ |f_n|\longrightarrow0
\right\},
\]
with coefficientwise addition and the Gauss norm
$\Gauss{F}=\sup_n|f_n|$, where $F=\sum_{n\geq0}f_nz^n$.
Since $D$ is complete, this space is complete, and the
truncations of each series converge in the Gauss norm.
Thus it is the completion of $D[z;\sigma,\delta]$
as a normed additive group.

From the Ore relation and the assumptions on $\sigma$ and
$\delta$ we have
\[
\|zq\|_G\leq\|q\|_G
\qquad(q\in D[z;\sigma,\delta]).
\]
Consequently, for $p=\sum_i p_i z^i$,
\[
\|pq\|_G
\leq \max_i\bigl(|p_i|\|z^iq\|_G\bigr)
\leq \|p\|_G\|q\|_G.
\]
Multiplication therefore extends uniquely and continuously
to the completion: if $F_N$ and $G_N$ are the polynomial
truncations of $F$ and $G$, set
\[
FG=\lim_{N\to\infty}F_NG_N.
\]
The displayed estimate ensures that this limit exists
and is independent of the polynomial approximations.
Associativity, distributivity, and the identity pass
to the completion by continuity. Hence
$D\langle z;\sigma,\delta\rangle$ is a complete
associative ring with identity, and
\[
\|FG\|_G\leq\|F\|_G\|G\|_G.
\]

\begin{definition}\label{def:seriesring}
	We call $\Ore$ the \emph{restricted Ore series ring}, or \emph{skew Tate
		ring}.
\end{definition}

A related construction for differential operators, with $\sigma=\id$,
appears in \cite[\S2.2]{ArdakovWadsley}.

Recall that right evaluation is determined by
\[
N_0^{\sigma,\delta}(a)=1,\qquad
N_{n+1}^{\sigma,\delta}(a)
=\sigma\bigl(N_n^{\sigma,\delta}(a)\bigr)a
+\delta\bigl(N_n^{\sigma,\delta}(a)\bigr).
\]
For $a\in\Oh$, induction using \eqref{eq:bounds} gives
$|N_n^{\sigma,\delta}(a)|\leq1$. Hence
\[
|p(a)-q(a)|\leq\Gauss{p-q}\qquad(p,q\in D[z;\sigma,\delta]).
\]
Right evaluation at $a$ therefore extends uniquely to a continuous map
$\Ore\to D$. Explicitly, for $f=\sum_{n\geq0}f_nz^n$,
\[
f(a)=\sum_{n\geq0}f_nN_n^{\sigma,\delta}(a),\qquad
|f(a)|\leq\Gauss{f}.
\]
For $f\neq0$, define its \emph{Gauss index} by
\[
d(f)=\max\{n:|f_n|=\Gauss{f}\}.
\]
This maximum exists because $|f_n|\to0$.

\Needspace{7\baselineskip}
\begin{lemma}\label{lem:division}
	Let $a\in\Oh$ and $f\in\Ore$. There is a unique $g\in\Ore$ such that
	\[
	f(z)=g(z)(z-a)+f(a).
	\]
	Moreover, for every nonzero $g\in\Ore$,
	\begin{equation}\label{eq:index-division}
		\Gauss{g(z)(z-a)}=\Gauss{g},\qquad
		d\bigl(g(z)(z-a)\bigr)=d(g)+1.
	\end{equation}
\end{lemma}
\begin{proof}
	Write $N_n=N_n^{\sigma,\delta}(a)$. Polynomial division gives
	$z^n=q_n(z)(z-a)+N_n$, where $q_0=0$ and $q_{n+1}=zq_n+\sigma(N_n)$.
	It follows by induction that $\Gauss{q_n}\leq1$. Thus
	$g=\sum_{n\geq0}f_nq_n$ converges in $\Ore$, and taking limits of the
	polynomial division identities gives the required expression for $f$.
	
	To prove \eqref{eq:index-division}, put $m=d(g)$ and $M=\Gauss{g}$.
	The coefficient of $z^{m+1}$ in $gz$ is $g_m$. Only terms $g_i z^i a$
	with $i\geq m+1$ contribute to this coefficient in $ga$, and their sum has
	absolute value at most $\sup_{i>m}|g_i|<M$. Hence the coefficient of
	$z^{m+1}$ in $g(z)(z-a)$ has absolute value $M$. All coefficients of
	higher degree have absolute value less than $M$, while the Gauss norm
	of the product is at most $M$. This proves \eqref{eq:index-division}.
	It also proves uniqueness, since a nonzero product $g(z)(z-a)$ cannot
	be zero.
\end{proof}

We can now prove the required form of Strassmann's theorem. For
$u\in D^\times$, recall that
\[
a^u=\sigma(u)au^{-1}+\delta(u)u^{-1},\qquad
\Delta_{\sigma,\delta}(a)=\{a^u:u\in D^\times\}.
\]

\Needspace{7\baselineskip}
\begin{theorem}[Strassmann theorem for restricted Ore series]
	\label{thm:ore-strassmann}
	Under \eqref{eq:bounds}, the zeros in $\Oh$ of a nonzero series
	$f\in\Ore$ meet at most $d(f)$ distinct $(\sigma,\delta)$-conjugacy
	classes in $D$. Thus, if $Z_{\Oh}(f)=\{a\in\Oh:f(a)=0\}$, there are
	$a_1,\ldots,a_r\in\Oh$, with $r\leq d(f)$, such that
	\[
	Z_{\Oh}(f)=\bigcup_{i=1}^r
	\bigl(Z_{\Oh}(f)\cap\Delta_{\sigma,\delta}(a_i)\bigr).
	\]
\end{theorem}

\begin{proof}
	We proceed by induction on $d(f)$. If $d(f)=0$, then, at every $a\in\Oh$,
	the constant term has absolute value greater than that of the sum of
	the remaining terms. Thus $f(a)\neq0$.
	
	Assume that $d(f)>0$. If $f$ has no zero in $\Oh$, there is nothing to
	prove. Otherwise, choose $a\in Z_{\Oh}(f)$. By Lemma~\ref{lem:division},
	\[
	f(z)=g(z)(z-a),\qquad d(g)=d(f)-1.
	\]
	Let $b\in Z_{\Oh}(f)$ belong to a conjugacy class different from that
	of $a$, and put $u=b-a$. Then $u\neq0$, and
	\[
	|b^u|=|\sigma(u)b+\delta(u)|\,|u|^{-1}
	\leq\max\{|b|,1\}\leq1.
	\]
	The polynomial product formula, applied to truncations
	of $g$ and followed by passage to the limit, gives
	\[
	0=f(b)=g(b^u)u.
	\]
	Consequently, $b^u$ is a zero of $g$ in $\Oh$ and belongs to the same
	$(\sigma,\delta)$-conjugacy class as $b$. Thus every class meeting
	$Z_{\Oh}(f)$, except possibly the class of $a$, also meets
	$Z_{\Oh}(g)$. By induction there are at most $d(g)$ such classes.
	The result follows.
\end{proof}

\begin{corollary}\label{cor:centralzeros}
	If $\sigma=\id$ and $\delta=0$, a nonzero restricted series
	$f\in D\langle z\rangle$ has at most $d(f)$ zeros in $Z(D)\cap\Oh$.
\end{corollary}

\begin{proof}
	The ordinary conjugacy class of a central element consists of that
	element alone. Apply Theorem~\ref{thm:ore-strassmann}.
\end{proof}

For finite-dimensional algebras, we obtain a corresponding statement for
scalar zeros. In what follows, $z$ is central and $A\langle z\rangle$
denotes the series whose coefficients tend to zero in the
finite-dimensional $p$-adic topology.

\Needspace{6\baselineskip}
\begin{theorem}\label{thm:scalar-strassmann}
	Let $A$ be a finite-dimensional $\Qp$-algebra and let
	$f(z)=\sum_{n\geq0}a_nz^n\in A\langle z\rangle$. If
	\[
	\{c\in\Zp:f(c)=0\}
	\]
	is infinite, then $f=0$.
\end{theorem}

\begin{proof}
	Choose a $\Qp$-basis $e_1,\ldots,e_h$ of $A$ and write
	\[
	f(z)=\sum_{i=1}^h e_i f_i(z).
	\]
	The coordinate maps are continuous, so $f_i\in\Qp\langle z\rangle$.
	For every $c\in\Zp$,
	\[
	f(c)=0\quad\Longleftrightarrow\quad f_i(c)=0
	\quad\text{for all }1\leq i\leq h.
	\]
	Thus each $f_i$ has infinitely many zeros in $\Zp$. By the classical
	Strassmann theorem \cite{Strassmann}, or by
	Corollary~\ref{cor:centralzeros} with $D=\Qp$, each $f_i$ is zero.
	Hence $f=0$.
\end{proof}

There is also a module interpretation of this argument. With the notation
of the proof, put $T=\Qp\langle z\rangle$ and $M=T/(f_1,\ldots,f_h)$.
For $c\in\Zp$, evaluation gives
\[
M/(z-c)M\cong\Qp/(f_1(c),\ldots,f_h(c)).
\]
Hence $f(c)=0$ if and only if this fibre is nonzero. This relates the
scalar-zero statement to the module-theoretic viewpoint of
Bell--Satriano--Sierra \cite[Appendix]{BellSatrianoSierra}.

\begin{remark}\label{rem:scalars}
	Suppose that $\sigma|_{\Qp}=\id$ and $\delta|_{\Qp}=0$. Then
	$N_n^{\sigma,\delta}(c)=c^n$ for $c\in\Qp$, so right Ore evaluation at
	scalars agrees with ordinary evaluation. Theorem~\ref{thm:scalar-strassmann}
	therefore applies to scalar zeros of restricted Ore series as well.
	The hypothesis concerns zeros that are themselves scalars. Zeros in
	infinitely many conjugacy classes represented by scalars do not suffice,
	as the following example shows.
\end{remark}

\Needspace{9\baselineskip}
\begin{example}\label{ex:matrix}
	Let $A=M_2(\Qp)$, let $H=\diag(1,-1)$, and set
	\[
	\sigma(X)=HXH^{-1},\qquad \delta=0,\qquad
	f(z)=E_{11}-E_{12}z,
	\]
	where $E_{ij}$ are the matrix units. For $c\in\Qp^\times$, put
	\[
	U_c=\begin{pmatrix}-c&c\\1&1\end{pmatrix},\qquad
	b_c=\begin{pmatrix}0&-c^2\\1&0\end{pmatrix}.
	\]
	Since $\det U_c=-2c\neq0$, the matrix $U_c$ is invertible. Direct
	computation gives
	\[
	b_c=\sigma(U_c)(cI)U_c^{-1},\qquad
	f(b_c)=0,\qquad f(cI)=E_{11}-cE_{12}\neq0.
	\]
	If $cI$ and $dI$ are $\sigma$-conjugate, then $cH^{-1}$ and $dH^{-1}$
	are ordinarily similar. Comparing determinants gives $c^2=d^2$.
	Taking $c=p^r$, with $r\geq0$, therefore yields infinitely many distinct
	classes represented by scalars in $\Zp$, each containing a zero of $f$.
	Moreover, all these zeros $b_c$ have entries in $\Zp$, although $f$ is
	a nonzero polynomial with no scalar zero.
\end{example}

\section{Skolem--Mahler--Lech theorem}\label{sec:sml}

In this section we prove Theorem~2. We first show that a right discrete valuation ring of characteristic zero with finite residue field embeds
in a finite-dimensional $\Qp$-algebra. We then reduce the skew recurrence
to finitely many ordinary linear recurrences. We also record the
$p$-adic interpolation argument for unit power sums.	

Recall that a \emph{right discrete valuation ring}, or \emph{right DVR},
is a domain $R$ with a nonzero nonunit $\pi$ such that every nonzero
element of $R$ has the form $\pi^n u$, where $n\geq0$ and $u\in R^\times$.
We call $\pi$ a \emph{uniformizer}.

\begin{lemma}\label{lem:dvr}
	Let $R$ be a right DVR. Then:
	\begin{enumerate}
		\item $R$ is local, with two-sided maximal ideal $\m=\pi R$;
		\item every nonzero right ideal is $\pi^nR$ for some $n\geq0$, and $R$
		is right PID;
		\item the rule $\nu(\pi^nu)=n$ defines a discrete valuation, with
		$\m^n=\pi^nR$;
		\item the $\m$-adic completion $\widehat R$ is a complete right DVR, and
		the natural map $R\to\widehat R$ is injective.
	\end{enumerate}
	Every automorphism of $R$ preserves $\nu$ and extends uniquely to a
	continuous automorphism of $\widehat R$.
\end{lemma}
\begin{proof}
	Since one-sided inverses in a domain are two-sided and the set of
	nonunits of $R$ is $\pi R$, we have $\m=\pi R$ is a two-sided ideal.
	Thus $R$ is local. The exponent in $\pi^n u$ is unique
	by cancellation. Choosing an element of least exponent
	in any nonzero right ideal $I$ gives $I=\pi^nR$.
	This proves (1) and (2).
		
	Since $\m$ is two-sided, $\m^n=\pi^nR$. Left multiplication by
	a unit preserves each $\m^n$, so $\nu(ux)=\nu(x)$ for $u\in R^\times$.
	Together with $\nu(\pi^nx)=n+\nu(x)$, this gives
	\[
	\nu(xy)=\nu(x)+\nu(y),\qquad
	\nu(x+y)\geq\min\{\nu(x),\nu(y)\},
	\]
	where $\nu(0)=+\infty$. This proves (3), and $\bigcap_n\m^n=0$.	
	
	Thus $R$ embeds in $\widehat R=\varprojlim_n R/\m^n$. A Cauchy sequence
	representing a nonzero element has eventually constant finite valuation:
	once a difference has valuation greater than that of a fixed nonzero
	term, both terms have the same valuation. These eventual values are
	independent of the chosen representatives. For nonzero $x,y\in\widehat R$,
	choose Cauchy representatives $(x_i)$ and $(y_i)$. For all sufficiently
	large $i$,
	\[
	\nu(x_i y_i)=\nu(x)+\nu(y)<+\infty.
	\]
	Hence $(x_i y_i)$ does not tend to zero, and $xy\neq0$. The valuation
	identities on $R$ therefore extend to $\widehat R$.
	
	If $\nu(x)=n$, choose approximants $x_i=\pi^nu_i$ with $u_i\in R^\times$.
	Then
	\[
	\nu(u_i-u_j)=\nu(x_i-x_j)-n,\qquad
	\nu(u_i^{-1}-u_j^{-1})=\nu(u_i-u_j).
	\]
	Both $(u_i)$ and $(u_i^{-1})$ are Cauchy. Their limits are mutual
	inverses, so $x=\pi^nu$ for a unit $u\in\widehat R$. This proves (4).	
	Finally, an automorphism preserves the nonunits and all powers of $\m$.
	It therefore preserves $\nu$ and extends, together with its inverse,
	to the completion.
\end{proof}
 
\begin{proposition}\label{prop:finite}
	Let $R$ be a right DVR of characteristic zero whose residue field is
	finite of characteristic $p$. Then $\widehat R$ is a finite free module over
	a central copy of $\Zp$, and $D=\widehat R[1/p]$ is a finite-dimensional
	division algebra over $\Qp$. In particular, $R$ embeds in a
	finite-dimensional $\Qp$-algebra.
\end{proposition}

\begin{proof}
	Put $e=\nu(p)>0$. Since $p$ is central and nonzero, $p^nR=\m^{en}$ ($n\geq0$). These ideals form a cofinal family among the powers of $\m$, so the
	$p$-adic and valuation topologies agree. If an integer $a$ is prime to
	$p$, its image in $R/\m$ is nonzero, and $\nu(a)=0$. Consequently, $\nu(n)=e v_p(n)$ ($0\neq n\in\Z$). 
	
	For $\alpha\in\Zp$, choose integers $n_j\to\alpha$ $p$-adically and
	send $\alpha$ to $\lim_j n_j$ in $\widehat R$. This map is well defined and injective. Continuity of the ring operations
	shows that it is a ring homomorphism. Its image is central, since the
	integers are central.
	
	Set $\widehat m=\pi \widehat R$. We have $p\widehat R={\widehat m}^e$, and left multiplication
	by $\pi^i$ induces an additive isomorphism
	\[
	\widehat R/\widehat m\ \longrightarrow\ \widehat m^i/\widehat m^{i+1}.
	\]
	Since $\widehat R/\widehat m\cong R/\m$ is finite, the quotient
	$\widehat R/p\widehat R$ is a finite-dimensional $\F_p$-vector space. Choose
	lifts $w_1,\ldots,w_h$ of a basis. For $x\in\widehat R$, successive
	reduction modulo $p$ gives, for each $N\geq1$,
	\[
	x=\sum_{i=1}^h\left(\sum_{j=0}^{N-1}c_{ij}p^j\right)w_i+p^Nx_N,
	\qquad c_{ij}\in\{0,\ldots,p-1\},\quad x_N\in\widehat R.
	\]
	As $\nu(p^Nx_N)\geq Ne$, the remainder tends to zero. Hence
	\[
	x=\sum_{i=1}^h\left(\sum_{j\geq0}c_{ij}p^j\right)w_i.
	\]
	Thus $\widehat R$ is finitely generated over $\Zp$. It is torsion-free
	because it is a domain, and therefore it is free.
	
	Central localization makes $D=\widehat R[1/p]$ a finite-dimensional
	$\Qp$-algebra and a domain. Left multiplication by a nonzero element
	of $D$ is an injective endomorphism of a finite-dimensional vector
	space, and hence is surjective. Such an element has a right inverse,
	which is also a left inverse since $D$ is a domain. Thus $D$ is a
	division algebra.
\end{proof}
 
The valuation extends to $D$ by $\nu(x/p^r)=\nu(x)-re$, where $x\in\widehat R$ and $r\geq0$.
Notice that $\widehat R=\{x\in D:\nu(x)\geq0\}$. To see that $D$ is
complete, let $(x_n)$ be Cauchy. Choose $N$ such that
$\nu(x_n-x_N)\geq0$ for $n\geq N$. Then
\[
\nu(x_n)\geq\min\{\nu(x_N),0\}\qquad(n\geq N).
\]
Including the finitely many earlier terms, the valuations of the whole
sequence are bounded below. Choose $r\geq0$ so that $p^rx_n\in\widehat R$
for every $n$. The sequence $(p^rx_n)$ is Cauchy in $\widehat R$ and
converges there to some $y$. Hence $x_n\to p^{-r}y$ in $D$.

Also $D=Q_r(\widehat R)$, since every element of $D$ is a fraction with
numerator in $\widehat R$ and nonzero central denominator $p^r$.
Every automorphism of $R$ extends isometrically to $D$. It fixes the
central copy of $\Qp$, by continuity and because it fixes $\Q$.

We shall use the following interpolation result for unit power sums.

\begin{lemma}[$p$-adic interpolation with ramification]
	\label{lem:interpolation}
	Let $D$ be a complete discretely valued division ring containing a
	central copy of $\Qp$, with $\nu(p)=e>0$ and
	$\nu|_{\Qp}=ev_p$. If $\lambda\in D$ satisfies
	\[
	\nu(\lambda)>\frac{e}{p-1},
	\]
	then
	\[
	L=\log(1+\lambda)=
	\sum_{j\geq1}(-1)^{j+1}\frac{\lambda^j}{j}
	\]
	converges, and $\nu(L)=\nu(\lambda)$ when $\lambda\neq0$. Moreover,
	the series in the central variable $z$,
	\[
	\Phi_\lambda(z)=\exp(zL)=\sum_{n\geq0}\frac{L^n}{n!}z^n,
	\]
	belongs to $D\langle z\rangle$ and satisfies
	$\Phi_\lambda(r)=(1+\lambda)^r$ for every $r\in\Z$.
\end{lemma}

\begin{proof}
	The case $\lambda=0$ is immediate. Suppose that $\lambda\neq0$.
	For $j\geq2$, the inequality $v_p(j)\leq(j-1)/(p-1)$ gives
	\[
	\nu(\lambda^j/j)
	\geq\nu(\lambda)+(j-1)\left(\nu(\lambda)-\frac{e}{p-1}\right)
	>\nu(\lambda).
	\]
	The valuations tend to $+\infty$, so the logarithm converges and its
	first term determines its valuation. Also,
	\[
	\nu(L^n/n!)=n\nu(L)-ev_p(n!)
	\geq n\left(\nu(L)-\frac{e}{p-1}\right)\longrightarrow+\infty.
	\]
	Thus $\Phi_\lambda$ is restricted. All terms lie in the closure of the
	commutative subalgebra generated by $\lambda$ and $\Qp$. The usual
	convergent logarithm and exponential identities therefore apply
	\cite{Cassels}, and give $\exp\bigl(r\log(1+\lambda)\bigr)=(1+\lambda)^r$
	for $r\in\Z$.
\end{proof}

In the setting of Proposition~\ref{prop:finite}, it is enough to take
$\lambda\in p\widehat R$ when $p$ is odd and $\lambda\in4\widehat R$ when
$p=2$. 

\begin{corollary}[Unit power sums]\label{cor:units}
	Let $D=\widehat R[1/p]$ be as in Proposition~\ref{prop:finite}. For
	$b_1,\ldots,b_t\in\widehat R^\times$ and $c_j,d_j\in D$, the sequence
	\[
	x_n=\sum_{j=1}^t c_j b_j^n d_j\qquad(n\geq0)
	\]
	has a zero set with the SML property.
\end{corollary}

\begin{proof}
	Let $q$ be the order of the residue field. Then $b_j^{q-1}=1+u_j$
	with $u_j\in\widehat m$. For $0\neq u\in\widehat m$, the binomial formula gives
	\[
	\nu\bigl((1+u)^p-1\bigr)
	\geq\min\{e+\nu(u),p\nu(u)\}>\nu(u).
	\]
	The valuation is discrete, so repeated $p$th powers make this valuation
	arbitrarily large, unless the result is already $1$. Choose
	$L=(q-1)p^h$ such that
	$\nu(b_j^L-1)>e/(p-1)$ for every $j$.
	
	For $0\leq r<L$, Lemma~\ref{lem:interpolation} gives a restricted series
	\[
	F_r(z)=\sum_{j=1}^t c_j b_j^r
	\exp\bigl(z\log(b_j^L)\bigr)d_j
	\in D\langle z\rangle
	\]
	such that $F_r(n)=x_{r+Ln}$ for $n\geq0$. If $F_r=0$, the entire
	progression $r+L\N$ consists of zeros. Otherwise,
	Corollary~\ref{cor:centralzeros} gives only finitely many zeros on this
	progression. Taking the union over $r$ proves the result. 
\end{proof}

We now give the reduction used to prove Theorems~2 and~3. Recall that a
set has the SML property if it is the union of a finite set and finitely
many arithmetic progressions $b+d\N$, with $b\geq0$ and $d\geq1$.
Such sets are closed under finite intersections and finite modifications.

\begin{lemma}[Periodic-coefficient reduction]\label{lem:periodic}
	Let $R$ be a unital subring of a finite-dimensional $F$-algebra $A$,
	where $F$ has characteristic zero. Let $\sigma\in\Aut(R)$, and let
	$(s_n)_{n\geq0}$ satisfy the skew recurrence
	\[
	s_n=\sum_{j=1}^k a_j\sigma^j(s_{n-j})\qquad(n\geq k)
	\]
	in $R$. Suppose that, for some $m\geq1$,
	\[
	\sigma^m(a_j)=a_j\qquad(1\leq j\leq k).
	\]
	Then $\{n\geq0:s_n=0\}$ has the SML property.
\end{lemma}

\begin{proof}
	Set $u_n=\sigma^{-n}(s_n)$. Applying $\sigma^{-n}$ to the recurrence,
	we obtain
	\begin{equation}\label{eq:untwisted}
		u_n=\sum_{j=1}^k\sigma^{-n}(a_j)u_{n-j}\qquad(n\geq k).
	\end{equation}
	The coefficients are periodic in $n$, with period $m$. For
	$n\geq k-1$, put
	\[
	U_n=(u_n,u_{n-1},\ldots,u_{n-k+1})^{\mathsf T}\in A^k.
	\]
	Let $C_n$ be the $k\times k$ matrix whose first row is
	$(\sigma^{-n}(a_1),\ldots,\sigma^{-n}(a_k))$, whose entries immediately
	below the diagonal are $1$, and whose remaining entries are zero.
	Then
	\[
	U_n=C_nU_{n-1}\quad(n\geq k),\qquad C_{n+m}=C_n.
	\]
	For $r\in\{k-1,k,\ldots,k+m-2\}$, set
	\[
	B_r=C_{r+m}C_{r+m-1}\cdots C_{r+1}.
	\]
	Grouping successive blocks of $m$ factors, in this order, gives
	\begin{equation}\label{eq:blocks}
		U_{r+m\ell}=B_r^\ell U_r\qquad(\ell\geq0).
	\end{equation}
	
	The map $v\mapsto B_rv$ is an $F$-linear endomorphism of $A^k$, a
	vector space of dimension $k\dim_F A$. By the Cayley--Hamilton theorem,
	each $F$-coordinate of the first component of $B_r^\ell U_r$ satisfies
	an ordinary scalar linear recurrence. Theorem~1(A) shows that its
	zero set has the SML property. The intersection of these finitely many
	zero sets is
	\[
	\{\ell\geq0:u_{r+m\ell}=0\},
	\]
	so this set also has the SML property. Its image under
	$\ell\mapsto r+m\ell$ has the same property. The chosen values of
	$r$ cover all indices $n\geq k-1$. Adding the zeros in the finite
	initial segment, and using $u_n=0$ if and only if $s_n=0$, proves
	the assertion.
\end{proof}

\begin{proof}[Proof of Theorem~2]
	The finitely many recurrence coefficients have finite $\sigma$-orbits,
	so a common positive integer $m$ fixes all of them. By
	Proposition~\ref{prop:finite}, the ring $R$ embeds in the
	finite-dimensional $\Qp$-algebra $D=\widehat R[1/p]$. Apply
	Lemma~\ref{lem:periodic} with $F=\Qp$ and $A=D$.
\end{proof}

We conclude by relating this proof to the power sums in Theorem~5.
Assume that we are in the setting of that theorem with
$D=\widehat R[1/p]$ as in Proposition~\ref{prop:finite}, and that $\sigma$
preserves $\widehat R$. Suppose that $\sigma^h$ fixes every $\alpha_j$ and
$\beta_j$. For $0\leq r<h$, put
\[
a_{rj}=\sigma^{r-k}(\alpha_j),\qquad
b_{rj}=\sigma^{r-k}(\beta_j).
\]
Here $N_n=N_n^{\sigma^{-1},0}$, as in Section~3. Since
$\sigma^h(a_{rj})=a_{rj}$, its defining product gives
\[
N_{r+h\ell}(a_{rj})=N_r(a_{rj})N_h(a_{rj})^\ell.
\]
Substitution in formula~(7) yields
\begin{equation}\label{eq:powersums}
	s_{r+h\ell}=\sum_{j=1}^k
	N_r(a_{rj})N_h(a_{rj})^\ell b_{rj}.
\end{equation}
If the $\alpha_j$ are units of $\widehat R$, then the $N_h(a_{rj})$ are
units, and Corollary~\ref{cor:units} applies to each progression.

The unit condition can be checked from the recurrence polynomial in
this valued setting. Since $\sigma$ preserves the valuation,
$\nu(N_i(a))=i\nu(a)$ for $a\neq0$. If $a$ has negative valuation,
the leading term of a monic polynomial with coefficients in $\widehat R$
has strictly smaller valuation than every other term at $a$. Hence
$a$ cannot be a root. If the constant coefficient is a unit, an
element of positive valuation cannot be a root either, since the
constant term then has strictly smaller valuation than all the other
terms. Thus every root in $D$ is a unit in this case. The proof of
Theorem~2 through Lemma~\ref{lem:periodic} requires no such condition
on the roots.

For fields, Lemma~\ref{lem:periodic} gives the following consequence.

\begin{theorem}\label{thm:fields}
	Let $K$ be a field of characteristic zero and let $\sigma\in\Aut(K)$.
	If the coefficients of a skew linear recurrence in $K$ have finite
	$\sigma$-orbits, its zero set has the SML property. In particular, this
	holds when $\sigma$ has locally finite order.
\end{theorem}

\begin{proof}
	Apply Lemma~\ref{lem:periodic} with $R=A=F=K$. The matrices $B_r$ in
	\eqref{eq:blocks} act $K$-linearly, even when $\sigma$ does not fix
	every element of $K$.
\end{proof}

\section{SML property for finite-dimensional algebras}\label{sec:algebras}

The linear algebra underlying Lemma~\ref{lem:periodic} is also useful
for ordinary recurrences over algebras with zero divisors. 

\begin{lemma}\label{lem:linearorbit}
Let $F$ have characteristic zero, let $V$ be a finite-dimensional
$F$-vector space, and let $T\in\End_F(V)$. For $v\in V$ and an
$F$-linear subspace $W\subseteq V$, the set
\[
  \{n\geq0:T^nv\in W\}
\]
has the SML property.
\end{lemma}
\begin{proof}
Choose $F$-linear forms $\ell_1,\ldots,\ell_t$ whose common kernel is
$W$. If $\chi_T(X)=X^d+c_{d-1}X^{d-1}+\cdots+c_0$, the
Cayley--Hamilton theorem gives
\[
  \ell_i(T^{n+d}v)+\sum_{j=0}^{d-1}c_j\ell_i(T^{n+j}v)=0
       \qquad(n\geq0).
\]
Each scalar sequence has a zero set with the SML property by
Theorem~\ref{thm:classical}(A). Their finite intersection proves the
claim. The cases $V=0$ or $W=V$ are immediate.
\end{proof}

\begin{corollary}\label{cor:ordinaryalgebra}
Every ordinary linear recurrence sequence over a finite-dimensional
$F$-algebra $A$, with $\operatorname{char}F=0$ and fixed coefficients
on the left, has a zero set with the SML property.
\end{corollary}
\begin{proof}
The companion matrix of the recurrence acts $F$-linearly on $A^k$.
Apply Lemma~\ref{lem:linearorbit} to its state vector and the subspace
of vectors whose first component is zero, and add any finite initial
prefix. The characteristic polynomial used here is that of an
$F$-linear operator, not a polynomial obtained by taking a determinant
over the noncommutative algebra $A$.
\end{proof}

\begin{proof}[Proof of Theorem~\ref{thm:finitealg}]
Choose a common period for the finitely many recurrence coefficients
and apply Lemma~\ref{lem:periodic} with $R=A$. Local finiteness of
$\sigma$ guarantees this common period. 
\end{proof}

More generally, Lemma~\ref{lem:linearorbit} applies to any $F$-linear
observation of a state vector. It therefore also describes the times
at which such an orbit enters an arbitrary prescribed $F$-linear
subspace. For a skew recurrence of length $k$, the ordinary scalar
recurrences on each residue class in Lemma~\ref{lem:periodic} have
order at most $k\dim_F A$.

\section{Open questions}\label{sec:questions}

\begin{question}
Let $D$ be a division ring of characteristic zero and
$\sigma\in\Aut(D)$. If the coefficients of a skew linear recurrence
have finite $\sigma$-orbits, must its zero set have the SML property
without an embedding of the relevant coefficient ring into a
finite-dimensional algebra over a field of characteristic zero?
\end{question}

\begin{question}
What additional hypotheses on an infinite-order automorphism and its
coefficient orbits replace periodicity in Lemma~\ref{lem:periodic}?
Relatedly, for a $\sigma$-derivation $\delta$ and an additive map
$T$ on a left $D$-vector space satisfying
\[
  T(av)=\sigma(a)T(v)+\delta(a)v,
\]
under what valuation or finiteness assumptions do the sets
$\{n:T^nv\in W\}$ have the SML property for suitable subspaces $W$?
\end{question}

\begin{question}
Which positive-characteristic analogues extend to division rings or
to skew recurrences? In the commutative case, Derksen's theorem
\cite{Derksen} describes zero sets of linear recurrences by finite
automata. Can comparable descriptions be obtained in the
noncommutative setting?
\end{question}

\section{Acknowledgments}

Part of this work was carried out during a visit to Universit\'e
d'Artois. The author thanks the university for its hospitality
and Professor Andr\'e Leroy for his support and helpful discussions.
The author is also grateful to the referee for a careful reading
of the manuscript and constructive comments that led to clearer
statements and substantial improvements in the proofs.

This work was partially supported by Apoio aos Novos Docentes (USP).

\end{document}